\documentclass[a4paper,11pt,reqno,oneside]{amsart}
\usepackage[T1]{fontenc}
\usepackage[utf8]{inputenc}
\usepackage{lmodern,amssymb,microtype}
\usepackage[width=165mm,top=21mm,bottom=21mm,headheight=14pt,headsep=13pt,footskip=25pt]{geometry}
\usepackage[unicode,hidelinks,bookmarksnumbered,
 pdftitle={Minimal blocking sets of size 3(q+1)/2 in PG(2,q)},
 pdfauthor={Bence Csajbók and Zsuzsa Weiner},
 pdfsubject={Classification of minimal blocking sets of size 3(q+1)/2 for odd q}]{hyperref}

\numberwithin{equation}{section}
\theoremstyle{plain}
\newtheorem{theorem}{Theorem}[section]
\newtheorem{result}[theorem]{Result}
\newtheorem{lemma}[theorem]{Lemma}
\newtheorem{proposition}[theorem]{Proposition}
\theoremstyle{definition}
\newtheorem{definition}[theorem]{Definition}

\newcommand{\F}{\mathbb F_q}
\newcommand{\PG}{\mathrm{PG}}
\newcommand{\AG}{\mathrm{AG}}
\newcommand{\T}{\mathcal T}
\title[Minimal blocking sets of size $3(q+1)/2$]{Minimal blocking sets of size $3(q+1)/2$ in $\PG(2,q)$}
\author[B. Csajbók]{Bence Csajbók\textsuperscript{1}}
\author[Zs. Weiner]{Zsuzsa Weiner\textsuperscript{2,3}}
\thanks{\textsuperscript{1}Department of Computer Science, ELTE Eötvös Loránd University,
Pázmány Péter sétány~1/C, H-1117 Budapest, Hungary.
\href{mailto:bence.csajbok@ttk.elte.hu}{\texttt{bence.csajbok@ttk.elte.hu}}}
\thanks{\textsuperscript{2}HUN-REN--ELTE Geometric and Algebraic Combinatorics Research Group,
Pázmány Péter sétány~1/C, H-1117 Budapest, Hungary.}
\thanks{\textsuperscript{3}Prezi.com, Budapest, Hungary.
\href{mailto:zsuzsa.weiner@gmail.com}{\texttt{zsuzsa.weiner@gmail.com}}}
\begin{document}
\begin{abstract}
We classify the minimal blocking sets of size
\(3(q+1)/2\) in \(\PG(2,q)\) for odd \(q\). Besides the projective
triangle there is, up to projective equivalence, one further example
for each of \(q=7,9,13\). For \(q=25\) we use a computer to determine
the possible sizes of the secants through a point.
\end{abstract}
\maketitle

\section{Introduction}

A blocking set in a projective plane is a set of points meeting every
line. It is called \emph{nontrivial} if it contains no line and
\emph{minimal} if none of its proper subsets is a blocking set.
Equivalently, a blocking set is minimal if there is a tangent at each
of its points. A line meeting a point set in exactly \(k\) points is
called a \(k\)-secant of the set. We shall call the \(1\)-secants
tangents, the \(2\)-secants bisecants and the \(3\)-secants trisecants.
A secant is a \(k\)-secant with \(k\ge2\).

Throughout this paper \(q=p^h\), where \(p\) is an odd prime.
Blokhuis~\cite{B} proved that a nontrivial blocking
set in \(\PG(2,p)\) has at least \(3(p+1)/2\) points. For \(p<41\),
Blokhuis, Brouwer and Wilbrink~\cite{BBW} classified the examples
attaining this bound. Apart from the projective triangle, there is
one further example for each of \(p=7,13\). It was conjectured that
the restriction \(p<41\) can be omitted, see~\cite[Conjecture~14.2.61]{BB}.

The \emph{projective triangle}
\[
  \T=\{(1:-s^2:0),\ (0:1:-s^2),\ (-s^2:0:1)\mid s\in\F\}
\]
has \((q+3)/2\) points on each side of the coordinate triangle and
\(3(q+1)/2\) points in all. A line with equation \(aX+bY+cZ=0\) contains a vertex
if \(abc=0\). Otherwise at least one of \(a/b,b/c,c/a\) is a square,
since their product is \(1\). Hence \(\T\) is a blocking set.
Through a point of a side outside \(\T\), the \(q\) other lines
each contain just one of the \(q\) points of \(\T\) off that side.
This gives a tangent at every point of \(\T\). We prove the following.

\begin{theorem}\label{main}
Let \(q\) be an odd prime power. Up to projective equivalence, the
projective triangle is the only minimal blocking set of size
\(3(q+1)/2\) in \(\PG(2,q)\) unless \(q\in\{7,9,13\}\). In each of
these three cases there is exactly one further example.
\end{theorem}

In prime order every nontrivial blocking set of this size is minimal
by the bound of Blokhuis. In view of the classification for primes
below \(41\) and the result of Pambianco and Storme~\cite{PS} for
\(q=9\), it remains to consider \(q\ge41\) and \(q=25,27\).

As we shall see in Section~2, a result of Csajbók~\cite{Cs} implies
that a minimal blocking set \(B\) of size \(3(q+1)/2\) is a projective
triangle if it has \((q+3)/2\) collinear points. To prove the existence
of such a line we count bisecants. Extending an argument of
Csajbók~\cite[Lemma~3.2]{Cs}, we show that for each \(P\in B\) the
other points of \(B\) on the bisecants through \(P\) lie on a line
\(a_P\). The key step is to show that \(a_P\) determines \(P\)
whenever at least four bisecants pass through \(P\).

\section{Preliminaries}

Let \(B\) be a minimal blocking set of size \(3(q+1)/2\) in \(\PG(2,q)\),
where \(q\ge41\) or \(q\in\{25,27\}\). By minimality, \(B\) contains
no line. For any line \(a\) we have \(|B\setminus a|\ge q\), since
each of the \(q\) other lines through a fixed point of \(a\setminus B\)
contains a point of \(B\) outside \(a\). If equality holds for some
line \(a\), then \(B\) is said to be of \emph{Rédei type}.

The points at infinity of the secants of an affine point set \(U\)
are called the \emph{directions determined by} \(U\).

\begin{result}[Csajbók {\cite[Theorem 1.1]{Cs}}]\label{cs}
A set of \(q\) points in \(\AG(2,q)\) determining exactly \((q+3)/2\)
directions is affinely equivalent to
\(\{(x,x^{(q+1)/2})\mid x\in\F\}\).
\end{result}

Suppose that \(|B\setminus a|=q\) and take \(a\) as the line at
infinity. By minimality, \(B\cap a\) is precisely the set of directions
determined by \(B\setminus a\). Since \(|B\cap a|=(q+3)/2\) and
\(\T\) is of Rédei type, Result~\ref{cs} implies that \(B\) is
projectively equivalent to \(\T\).

From now on suppose that \(B\) is not of Rédei type. Thus every
line meets \(B\) in at most \((q+1)/2\) points.

\section{Tangents and secants through a point}\label{tangents}

We use the Rédei polynomial to count the tangents through a point
of \(B\). The same argument will allow us to divide by \(k-1\) when
taking centroids on a \(k\)-secant, \(k\ge2\).

In expressions over \(\F\) an integer denotes its image in the prime
subfield. In particular, \((q+1)/2=1/2\) in \(\F\). Subscripts denote partial
derivatives and primes denote ordinary formal derivatives.

Whenever we take a \(k\)-secant \(a\) as the line at infinity, we write
\(U=B\setminus a\). Then \(|U|=q+r\), where \(r=(q+3)/2-k\). We allow
\(a\) to be a tangent, so \(1\le r\le(q+1)/2\). Put \(O=(0:1:0)\),
\(P_t=(1:t:0)\), \(I=\{t\in\F:P_t\in B\}\) and
\[
 D(Y)=\prod_{t\in I}(Y-t),\qquad
 E(Y)=\prod_{t\in\F\setminus I}(Y-t),\qquad DE=Y^q-Y.
\]

Following Blokhuis, Pellikaan and Szőnyi~\cite[pp.~143, 146]{BPS},
write the Rédei polynomial of \(U\) as
\[
 H(X,Y)=\prod_{(x,y)\in U}(X+xY-y)=X^qF(X,Y)+G(X,Y),
 \qquad \deg_X G<q.
\]
Here \(F\) has total degree \(r\) and is monic of degree \(r\) in \(X\).
For \(t,z\in\F\), the multiplicity of \(z\) as a root of \(H(X,t)\)
is the number of points of \(U\) on the line \(Y=tX+z\).

\begin{lemma}\label{decomp}
There is a polynomial \(S\in\F[X,Y]\) of total degree at most \(r+|I|\)
such that
\begin{equation}\label{split}
 H=X^qF+G=(X^q-X)F+ES.
\end{equation}
\end{lemma}
\begin{proof}
Since \(B\) is a blocking set, every line of slope \(t\) meets \(U\)
if \(t\notin I\). Thus \(X^q-X\) divides \(H(X,t)\) for every such \(t\).
Writing
\[
 H=(X^q-X)F+G+XF,
\]
and observing that \(\deg_X(G+XF)<q\), we obtain
\(G(X,t)+XF(X,t)=0\) for every \(t\notin I\).
Hence \(E\) divides \(G+XF\). Put \(G+XF=ES\). Then
\(\deg S\le q+r-(q-|I|)=r+|I|\).
\end{proof}

For \(q=p\), the assertion on tangents is due to Blokhuis~\cite{B}.

\begin{proposition}\label{basic}
Each point of \(B\) lies on exactly \((q-1)/2\) tangents and
\((q+3)/2\) secants, at least one of which is a bisecant. Moreover,
\(p\nmid k-1\) for every \(k\)-secant with \(k\ge2\).
\end{proposition}
\begin{proof}
We shall use the following observation twice (see Blokhuis~\cite{B}
and the proof of Theorem~2.1 in~\cite{BBW}). If \(A\) splits over
\(\F\) and \(T\) vanishes at every root of \(A\), then \(A\mid TA'\),
since differentiation lowers the multiplicity of a root by at most one.

Fix \(P\in B\) and take a tangent at \(P\) as the line at infinity,
with \(P=O\). Then \(I=\varnothing\) and \(r=(q+1)/2\), so \eqref{split} gives
\[
 H=(X^q-X)F+(Y^q-Y)S,\qquad \deg S\le\deg_X F=\deg F=\frac{q+1}2.
\]
For \(t\in\F\) we have \(H(X,t)=(X^q-X)F(X,t)\). Thus \(F(X,t)\)
splits over \(\F\) and its roots are precisely the multiple roots of
\(H(X,t)\). If \(z\) is such a root, at least two factors of \(H\)
vanish at \((z,t)\). Hence \(S(z,t)=-H_Y(z,t)=0\), and our observation
gives
\[
                    F(X,t)\mid S(X,t)F_X(X,t).
\]

Divide \(SF_X\) by \(F\) in \(X\). Since \(F\) is monic in \(X\),
we may put \(Y=t\) before or after the division. Thus the remainder
vanishes identically in \(X\) for every \(t\in\F\) and is divisible
by \(Y^q-Y\). As \(\deg_X F=\deg F\), no step of the division
increases the total degree. Hence the degree of the remainder is at
most \((q+1)/2+(q-1)/2=q\), so
\begin{equation}\label{remainder}
             SF_X=FQ+\kappa(Y^q-Y),\qquad \deg Q\le\frac{q-1}2,\quad \kappa\in\F .
\end{equation}

By minimality, each \((x,y)\in U\) lies on a tangent of finite slope
\(t\), since the vertical line through \((x,y)\) contains \(P\).
Then \(y-xt\) is a simple root of \(H(X,t)\), so \(F(y-xt,t)\ne0\).
Thus no factor \(X+xY-y\) of \(H\) divides \(F\). Any common factor
of \(F\) and \(S\) divides \(H\), so \(\gcd(F,S)=1\). If \(\kappa=0\),
\eqref{remainder} would give \(F\mid F_X\), which is impossible since
\(p\nmid(q+1)/2\).

To count the secants through \(P\), we consider the highest degree
terms of \(H\). Denote the homogeneous part of degree \(i\) of a
polynomial \(A\) by \(A_{[i]}\). Put \(f=F_{[(q+1)/2]}(X,1)\),
\(g=S_{[(q+1)/2]}(X,1)\) and
\[
 h=H_{[(3q+1)/2]}(X,1)=\prod_{(x,y)\in U}(X+x)=X^qf+g,\qquad u=Xf+g.
\]
The multiplicity of \(-z\) in \(h\) is the number of points of \(U\)
on the line \(X=z\). Taking the terms of degree \(q\) in
\eqref{remainder} and putting \(Y=1\) gives
\(gf'=fQ_{[(q-1)/2]}(X,1)+\kappa\).

Since \(h(t)=u(t)\) for every \(t\in\F\), our observation now gives
\(h\mid uh'\). It follows by the product rule that
\[
 uf'-f\sum_{(x,y)\in U}\frac{u(X)}{X+x}
       =uf'-f\frac{uh'}{h}
       =\frac{u(gf'-fg')}{h}
\]
is a polynomial. Since the terms of degree \(q\) in \(gf'-fg'\)
cancel, the numerator on the right has degree at most
\((q+3)/2+q-1=(3q+1)/2=\deg h\). Thus the polynomial is constant.
Reducing the left-hand side modulo \(f\) gives
\(uf'\equiv gf'\equiv\kappa\pmod f\), so the constant is \(\kappa\).

If \(X=z\) is a \(k\)-secant, \(k\ge2\), then \(u(-z)=0\).
At \(X=-z\) only the \(k-1\) terms with \(x=z\) contribute to
the sum, each with value \(u'(-z)\). Thus
\begin{equation}\label{key}
                 \kappa=-(k-1)f(-z)u'(-z)\ne0.
\end{equation}
Hence \(p\nmid k-1\) and every root of \(h\) is a simple root of \(u\).
Since \(u(gf'-fg')=\kappa h\), we also have \(u\mid h\). Thus
\(h=uv\), where \(u\) is the product of the distinct monic linear
factors of \(h\). The \((q+3)/2\) roots of \(u\) correspond to the secants
through \(P\), leaving \((q-1)/2\) tangents.

If all these roots were multiple in \(h=u+(X^q-X)f\), then
\(u'-f\) would vanish at \((q+3)/2\) points, although it has degree
\((q+1)/2\) and leading coefficient \(1/2\). Thus \(P\) lies on a bisecant.
\end{proof}

We can now read off the roots of \(S(X,t)\) from the secants
through \(P_t\). We shall also need the highest degree terms of \(S\)
when the vertical point is outside \(B\).

\begin{lemma}\label{roots}
Let \(a\) be a \(k\)-secant, \(k\ge2\), and let \(t\in I\).
Then \(S(X,t)\) has degree \((q+1)/2\). Its roots are simple and
are precisely the values \(z\in\F\) for which the line \(Y=tX+z\)
meets \(U\).

If \(O\notin B\), the homogeneous part of degree \((q+3)/2\) of \(S\) is
\begin{equation}\label{top}
                         -XY^{k-1}F_{[r]}(X,Y).
\end{equation}
\end{lemma}
\begin{proof}
For \(z\in\F\) we have \(H(z,t)=E(t)S(z,t)\) with \(E(t)\ne0\).
By Proposition~\ref{basic}, \(P_t\) lies on \((q+3)/2\) secants, one of
which is \(a\). Hence \(S(X,t)\) has exactly \((q+1)/2\) distinct roots
in \(\F\). It remains to show that \(\deg_X S\le(q+1)/2\).
If \(O\in B\), this follows from Lemma~\ref{decomp} since \(|I|=k-1\).

Suppose \(O\notin B\). Every vertical line meets \(U\), so
\(X^q-XY^{q-1}\) divides the homogeneous part of degree \(q+r\) of
\(H\). As \(r+1<q\), comparison of the terms of degree at least \(q\)
in \(X\) with \(H=X^qF+G\) gives
\[
         \prod_{(x,y)\in U}(X+xY)=(X^q-XY^{q-1})F_{[r]}(X,Y).
\]
Here \(\deg S\le(q+3)/2\) by Lemma~\ref{decomp}. Since \(E\) is monic
of degree \(q-k\), comparing terms of degree \(q+r\) in \eqref{split}
gives \eqref{top}. Since \(k\ge2\), the polynomial in \eqref{top}
has degree \(r+1\le(q+1)/2\) in \(X\). All remaining terms of \(S\)
have total degree at most \((q+1)/2\).
\end{proof}

\section{Centroid lines}\label{geometry}

Two distinct points of \(B\) are \emph{neighbours} if they span a bisecant.
We shall show that the set \(N(P)\) of neighbours of \(P\in B\) is
collinear. In fact, we shall prove somewhat more.

\begin{definition}\label{def:centroids}
Let \(P\in B\) and let \(a\) be a \(k\)-secant of \(B\) through \(P\),
\(k\ge2\). Choose an affine coordinate \(u\) on \(a\) with \(P\) at
infinity. If the remaining \(k-1\) points of \(B\) on \(a\) have
coordinates \(u_1,\ldots,u_{k-1}\), their \emph{centroid} \(C_P(a)\)
is the point with coordinate \(\bar u=(u_1+\cdots+u_{k-1})/(k-1)\).
\end{definition}

By Proposition~\ref{basic}, \(k-1\) is nonzero in \(\F\).
With \(P\) fixed at infinity, any change of coordinate on \(a\) is
given by an affine map \(f\). Since
\((f(u_1)+\cdots+f(u_{k-1}))/(k-1)=f(\bar u)\), the point \(C_P(a)\)
is independent of the choice of coordinate.
In particular, if \(PQ\) is a bisecant, then \(C_P(PQ)=Q\).

For \(q=p^h\) with \(h\ge2\), Csajbók~\cite[Lemma~3.2]{Cs} considered
a set of \(q\) points in \(\AG(2,q)\) for which the lines joining pairs
of points have between \((q+3)/2\) and \((q+p)/2\) distinct directions.
He showed that in each of these directions the centroids of the
nonempty sections are collinear. We adapt his argument to the
\((3q+1)/2\) points of \(B\) off a tangent.

\begin{lemma}\label{centroid}
Let \(P\in B\). The centroids \(C_P(a)\) for the \((q+3)/2\) secants \(a\)
through \(P\) are collinear. Consequently, the points of \(N(P)\) lie
on the same line, which does not pass through \(P\).
\end{lemma}
\begin{proof}
Take a tangent at \(P\) as the line at infinity, with \(P=O\).
Recall from Proposition~\ref{basic} that the multiplicity of \(-z\) in
\(h=H_{[(3q+1)/2]}(X,1)=X^qf+g=uv\) counts the points of \(U\) on \(X=z\).
We use the homogeneous part of degree \((3q-1)/2\) of \(H\) to find
the sum of their second coordinates.

Put \(f_1=F_{[(q-1)/2]}(X,1)\) and \(g_1=S_{[(q-1)/2]}(X,1)\).
Taking the constant term from one factor of \(H\) and the linear
terms from all the others gives
\[
 h_1=H_{[(3q-1)/2]}(X,1)=X^qf_1+g_1
    =-\sum_{(x,y)\in U}y\,\frac{h(X)}{X+x}.
\]
Since \(u\) is the product of the distinct monic linear factors of \(h\),
\(v=h/u\) divides every summand. Hence
\[
              \ell=\frac{fh_1-f_1h}{v}=\frac{fg_1-f_1g}{v}
\]
is a polynomial of degree at most \(q-\deg v=1\).

Let \(X=z\) be a \(k\)-secant, \(k\ge2\). At \(X=-z\) only the terms
with \(x=z\) contribute to \(h_1/v\). Hence, by \eqref{key},
\[
 \ell(-z)=-f(-z)u'(-z)\sum_{(z,y)\in U}y
         =\frac{\kappa}{k-1}\sum_{(z,y)\in U}y.
\]
Thus the centroid on \(X=z\) has coordinates
\(\bigl(z,\ell(-z)/\kappa\bigr)\). All \((q+3)/2\) centroids therefore
lie on the line \(\kappa Y=\ell(-X)\), which does not pass through \(P\).
\end{proof}

\begin{definition}\label{def:centroid-lines}
For \(P\in B\), let \(a_P\) denote the line containing the centroids
\(C_P(a)\) for all secants \(a\) through \(P\). We call \(a_P\) the
\emph{centroid line} of \(P\).
\end{definition}

We next show that the centroid lines of the points of \(B\) on a
line \(a\) are concurrent. If \(|B\cap a|\ge4\), we shall also need to
locate the point of concurrence in the pencil through each point of
\(B\cap a\).

\begin{lemma}\label{concur}
For every line \(a\) there is a point \(C_a\) common to the lines
\(a_P\), \(P\in B\cap a\). If \(|B\cap a|\ge4\), we may choose
\(C_a\notin a\) with the following property. In any affine coordinate on the
pencil through \(P\in B\cap a\) with \(a\) at infinity, the coordinate
of \(PC_a\) is the mean of the coordinates of the \((q+1)/2\) secants
through \(P\) different from \(a\).
\end{lemma}
\begin{proof}
Put \(k=|B\cap a|\). The assertion is immediate for \(k\le2\).

Suppose that \(k=3\) and take \(a\) as the line at infinity.
If \(p\ne3\), then \(|U|=3(q-1)/2\) is nonzero in \(\F\). Let
\[
                         C_a=\frac{1}{|U|}\sum_{u\in U}u
\]
be the centroid of \(U\). For \(P\in B\cap a\), the nonempty sections
\(U_i\) of \(U\) in direction \(P\) partition \(U\). Thus \(C_a\) is the
weighted mean of their centroids, with weights \(|U_i|\). By
Lemma~\ref{centroid} these centroids lie on \(a_P\), so \(C_a\in a_P\)
for every \(P\in B\cap a\). If \(p=3\), give the three points on
\(a\) coordinates \(\infty,0,1\). Then all three centroids \(C_P(a)\)
are the point with coordinate \(-1\).

Let \(k\ge4\). Take \(a\) at infinity with \(O\notin B\).
Since \(r+1\le(q-3)/2\), Lemma~\ref{roots} gives
\[
 S(X,Y)=\lambda X^{(q+1)/2}+S_1(Y)X^{(q-1)/2}+\cdots,\qquad
 \lambda\in\F^*,\qquad S_1(Y)=\mu Y+\nu .
\]
For \(t\in I\) write the equation of \(a_{P_t}\) as
\(X=A_t(Y-tX)+B_t\). The mean of the first coordinates on each
nonempty section \(Y=tX+z\) is \(A_tz+B_t\). Grouping the terms of
\(H_Y(X,t)/H(X,t)\) according to \(z=y-tx\) and using
\(A_tz+B_t=A_tX+B_t-A_t(X-z)\), we obtain
\begin{equation}\label{group}
 H_Y(X,t)=(A_tX+B_t)H_X(X,t)-rA_tH(X,t).
\end{equation}
Here we used \(|U|=r\) in \(\F\). Notice that \eqref{group} also
holds when \(O\in B\). Since \(\deg_X(XF)\le(q-3)/2\), the coefficients
of \(X^{(q+1)/2}\) and \(X^{(q-1)/2}\) in \(H\) are \(\lambda E\) and \(S_1 E\).
Comparing these coefficients in \eqref{group} and using \((q+1)/2-r=k-1\), we obtain
\[
 E'(t)=(k-1)A_tE(t),\qquad S_1'(t)=-A_tS_1(t)+\frac{\lambda}{2}B_t.
\]
Thus \(\lambda B_t/2=\mu+A_t(\mu t+\nu)\), so the point
\[
                    C_a=\left(\frac{2\mu}{\lambda},-\frac{2\nu}{\lambda}\right)
\]
lies on every \(a_{P_t}\). The line \(P_tC_a\) has equation \(Y=tX+z\)
with \(z=-2S_1(t)/\lambda\). This is the mean of the \((q+1)/2\) roots of
\(S(X,t)\), as required. Changing the coordinate on the pencil with
\(a\) fixed at infinity preserves the mean. Two points of \(B\cap a\)
therefore suffice to determine \(C_a\) uniquely by this property.
\end{proof}

For each \(a\) fix a point \(C_a\) as in Lemma~\ref{concur}.
If \(|B\cap a|\ge4\), we call \(C_a\) the \emph{centre} of \(a\).

\section{Bisecants through a point}\label{centres}

We shall need two lower bounds on the number of neighbours of \(P\).
The first depends on how many lines through \(P\) have a common
centre, the second on how many points of \(B\) lie on a single secant
through \(P\).
For the first bound, and again in Section~\ref{common}, we use
the following test for a bisecant.
Put \(V=S_X+D'F\). For \(t\in I\) and \(z\in\F\), \eqref{split} and
\(D'(t)E(t)=-1\) give
\begin{equation}\label{detect}
            H(z,t)=E(t)S(z,t),\qquad H_X(z,t)=E(t)V(z,t).
\end{equation}
Thus, at a root \(z\) of \(S(X,t)\) in \(\F\), we have \(V(z,t)\ne0\)
precisely when \(Y=tX+z\) is a bisecant.

\begin{lemma}\label{fixed}
Let \(a\) be a \(k\)-secant through \(P\in B\), where \(k\ge3\).
Put \(Z=a\cap a_P\) and \(r=(q+3)/2-k\).
\begin{enumerate}
\renewcommand{\labelenumi}{\textup{(\roman{enumi})}}
\item At most \(|N(P)|-1\) lines through \(P\) meet \(B\) in at least
four points and have centre \(Z\).
\item We have \(2|N(P)|\ge k-2r\).
\end{enumerate}
\end{lemma}
\begin{proof}
For \textup{(i)}, take \(a\) at infinity with \(P=P_0\), the point at
infinity of the horizontal lines, and \(O\in B\). Let \(w(z)\) be the
number of points of \(U\) on the line \(Y=z\) and put
\(s(X)=\prod_{w(z)>0}(X-z)\).
Then \(H(X,0)=\prod_{w(z)>0}(X-z)^{w(z)}\). By Lemma~\ref{roots},
\(\deg s=(q+1)/2\) and \(E(0)S(X,0)=cs(X)\) for some
\(c\in\F^*\). Hence
\[
 H(X,0)=(X^q-X)F(X,0)+cs(X),\qquad
 E(0)V(X,0)=cs'(X)-F(X,0).
\]
Since \(r\le(q-3)/2\), the polynomial \(V(X,0)\) has degree \((q-1)/2\).
As \(a\) is not a bisecant, \eqref{detect} shows that exactly
\((q+1)/2-|N(P)|\) roots of \(s\) are roots of \(V(X,0)\).

Let \(L\) be a line through \(P\) with \(|B\cap L|\ge4\) and \(C_L=Z\).
Since \(Z\notin L\), we have \(L\ne a\), say \(L\) has equation \(Y=z\).
In the pencil through \(P\) the change of coordinate
\(u\mapsto 1/(u-z)\) sends \(L\) to infinity and \(a=PZ\) to zero.
The line \(a\) therefore contributes zero to the mean in
Lemma~\ref{concur}, and we obtain
\[
             0=\sum_{\substack{s(u)=0\\u\ne z}}\frac1{u-z}
               =-\frac{s''(z)}{2s'(z)} .
\]
As \(z\) has multiplicity at least three in \(H(X,0)\), we have
\(0=H_{XX}(z,0)=cs''(z)-2F_X(z,0)\). Hence \(F_X(z,0)=0\), so
\(V_X(z,0)=0\) as well. Each such line gives a multiple root of
\(V(X,0)\). Thus there are at most
\((q-1)/2-((q+1)/2-|N(P)|)=|N(P)|-1\) such lines.

For \textup{(ii)}, take a tangent at \(P\) as the line at infinity,
with \(P=O\) and \(a\) the line \(X=0\). In the notation of
Proposition~\ref{basic}, \(h=X^qf+g=u+(X^q-X)f\).
Since \(0\) is a root of \(h\) of multiplicity \(k-1<q\), it has
the same multiplicity in \(g\).

If \(X=-z\) is a trisecant other than \(a\), then \(h(z)=h'(z)=0\).
Thus \(g(z)=-zf(z)\) and \(u'(z)=f(z)\), so \eqref{key} gives
\(\kappa=-2f(z)^2\). As \(z^{q+1}=z^2\), each such \(z\) is a root of
\[
                         2g(X)^2+\kappa X^{q+1}.
\]
This polynomial has degree at most \(q+1\) and a zero of multiplicity
exactly \(2(k-1)<q+1\) at \(0\). Hence at most \(q+1-2(k-1)=2r\)
of the \((q+1)/2\) secants through \(P\) other than \(a\) are trisecants.
Counting the points of \(B\setminus a\) on these secants gives
\[
        \frac{3(q+1)}2-k\ge\frac{3(q+1)}2-2|N(P)|-2r,
\]
as required.
\end{proof}

\section{Points with a common centroid line}\label{common}

For distinct lines \(a,b\) put \(W(a,b)=\{P\in B\cap a:a_P=b\}\).
Suppose \(P\ne C_a\), where \(a=a_P\), and put \(b=PC_a\).
Every neighbour \(Q\) of \(P\) lies on \(a\), and \(a_Q\) contains
both \(P\) and \(C_a\) by Lemma~\ref{concur}. Thus
\(N(P)\subseteq W(a,b)\) and \(P\in W(b,a)\). We shall compare
the sizes of these two sets.

Let \(a\) be a \(k\)-secant, \(k\ge4\), and \(W=W(a,b)\ne\varnothing\).
By Lemma~\ref{concur}, \(C_a\in b\setminus a\). Take \(a\) at infinity,
\(C_a\) as origin and \(b\) as \(X=0\). In the notation of
Section~\ref{tangents} we have \(O=a\cap b\). For \(t\in I\) the line
\(a_{P_t}\) passes through the origin and avoids \(P_t\), so we may write
\[
                     a_{P_t}:\quad X=-\alpha_t(Y-tX).
\]
Thus \(P_t\in W\) precisely when \(\alpha_t=0\).

For \(P_t\in W\) all neighbours of \(P_t\) lie on \(b\). Thus by
\eqref{detect}, a root \(z\) of \(S(X,t)\) satisfies \(zV(z,t)\ne0\)
precisely when \((0,z)\in N(P_t)\setminus\{C_a\}\). To cancel the
term of degree \((q+1)/2\) in \(XV\), put
\[
                            J=XV-\frac12 S,\qquad j=k-2 .
\]
Write \(S_i(Y)\) and \(J_i(Y)\) for the coefficients of \(X^{(q+1)/2-i}\)
in \(S\) and \(J\), respectively. By
Lemma~\ref{roots}, \(S_0=\lambda\in\F^*\) and \(\deg S_i\le i\) for
\(i<j\). The same bound holds for \(i=j\) if \(O\in B\). Otherwise
the leading term of \(S_j\) is \(-Y^{k-1}\).
Since \(V=S_X+D'F\) and \(F\) is monic of degree \(r=(q-1)/2-j\) in \(X\),
\begin{equation}\label{leading}
                J_i=-iS_i\quad(0\le i<j),\qquad J_j=-jS_j+D'.
\end{equation}
In particular, \(\deg_X J<(q+1)/2\). The following identities will yield
double roots in Lemma~\ref{twolines}.

\begin{lemma}\label{coefficients}
For \(t\in I\) we have
\begin{equation}\label{derivatives}
 D''(t)=2(k-1)\alpha_t D'(t),\qquad S_Y(X,t)=-\alpha_t J(X,t).
\end{equation}
Thus \(P_t\in W\) if and only if \(D''(t)=0\). In this case
\(S_Y(X,t)=J_Y(X,t)=0\).
\end{lemma}
\begin{proof}
Put \(A_t=-\alpha_t\) and \(B_t=0\) in \eqref{group}. Since the coefficient
of \(X^{(q+1)/2}\) in \(H\) is \(\lambda E\) whether or not \(O\in B\),
comparing coefficients gives
\[
 H_Y(X,t)=\alpha_t\bigl(rH(X,t)-XH_X(X,t)\bigr),\qquad
 E'(t)=-(k-1)\alpha_t E(t).
\]
Differentiating \(DE=Y^q-Y\) twice gives
\(D''(t)=-2D'(t)E'(t)/E(t)\), proving the first equality.

By \eqref{split}, \(H_X(X,t)=(X^q-X)F_X(X,t)+E(t)V(X,t)\), since
\(D'(t)E(t)=-1\). Divide both sides of the identity for \(H_Y(X,t)\)
by \(X^q-X\). Equating the quotients and then the remainders gives
\[
\begin{aligned}
 F_Y(X,t)&=\alpha_t\bigl(rF(X,t)-XF_X(X,t)\bigr),\\
 E'(t)S(X,t)+E(t)S_Y(X,t)&=\alpha_t E(t)\bigl(rS(X,t)-XV(X,t)\bigr).
\end{aligned}
\]
Here both remainders have degree at most \((q+1)/2<q\). Substituting for
\(E'(t)\) in the second equality and using \(r+k-1=(q+1)/2=1/2\) in \(\F\), we obtain \(S_Y(X,t)=-\alpha_t J(X,t)\).

As \(D'(t)\ne0\) and \(p\nmid k-1\) by Proposition~\ref{basic},
\(D''(t)=0\) if and only if \(\alpha_t=0\). Then
\(F_Y(X,t)=S_Y(X,t)=0\), so \(J_Y(X,t)=0\) follows from
\(J=X(S_X+D'F)-S/2\).
\end{proof}

We can now compare \(W(a,b)\) and \(W(b,a)\) when a bisecant joins
the two sets.

\begin{lemma}\label{twolines}
Let \(a,b\) be distinct lines and put \(W=W(a,b)\), \(W'=W(b,a)\).
Suppose one of the two sets contains at least four points.
If there are neighbours
\(P\in W\setminus\{C_b\}\) and \(Q\in W'\setminus\{C_a\}\), then
\(O=a\cap b\in B\) and
\[
        B\cap a=\{O\}\cup W,\qquad B\cap b=\{O\}\cup W',
        \qquad |W|=|W'|.
\]
\end{lemma}
\begin{proof}
Put \(u=|W|\), \(v=|W'|\) and assume \(u\ge v\). Then \(a\) is
a \(k\)-secant with \(k\ge u\ge4\), so we may use the above coordinates.
Since \(W'\ne\varnothing\), we have \(C_b\in a\).
For \(P_t\in W\setminus\{C_b\}\), each neighbour lies on \(b\) and its
centroid line contains both \(P_t\) and \(C_b\). These two points
determine \(a\), so
\[
                N(P_t)\subseteq W'\qquad(P_t\in W\setminus\{C_b\}).
\]

We first show that \(u\ge j\). No point lies on its own centroid line,
so \(O\notin W\cup W'\). Write \(P=P_{t_0}\) and \(Q=(0,z)\).
Since \(Q\ne C_a\), we have \(J(z,t_0)=zV(z,t_0)\ne0\) by \eqref{detect}.
On the other hand, \(J(X,t_0)\) vanishes at all but at most \(v\) of the
\((q+1)/2\) roots of \(S(X,t_0)\). Hence \(\deg_X J(X,t_0)\ge(q+1)/2-v\),
so \(J_i\ne0\) for some \(1\le i\le v\).

Suppose that \(u<j\). Since \(\deg S_i'\le i-1<u\) and \(S_i'\)
vanishes at the \(u\) parameters of \(W\), we have \(S_i'=0\).
Thus \(J_i'=0\) and \(J_i(t)D''(t)=0\) for \(t\in I\) by
\eqref{leading} and \eqref{derivatives}.

To see that \(D''\) vanishes even at the roots of \(J_i\) in \(I\),
consider the partial fraction decomposition of \(J_i/D^2\).
For \(t\in I\) the coefficient of \(1/(Y-t)\) is
\[
              \frac{J_i'(t)D'(t)-J_i(t)D''(t)}{D'(t)^3}=0.
\]
As \(\deg J_i<\deg D\), only terms of the form \(c_t/(Y-t)^2\) occur.
Thus \(J_i/D^2=R'\) for some rational function \(R\).
Since \(J_i'=0\), we obtain
\[
                       \frac1{D^2}=\left(\frac R{J_i}\right)'.
\]
A derivative has no term in \(1/(Y-t)\), so \(-D''(t)/D'(t)^3=0\)
for every \(t\in I\). By Lemma~\ref{coefficients} this gives
\(u=|I|\ge k-1\), a contradiction.

We next show that \(v>j\). Since \(u\ge j\), the same degree argument
gives \(S_i'=0\) for \(1\le i<j\), and also for \(i=j\) if \(O\in B\).
In each case the coefficient of \(Y^i\) in \(-iS_i\) is zero.
Hence by \eqref{leading},
\[
 \deg J_i<i\quad(1\le i<j),\qquad
 \deg J_j=\begin{cases}
 j   &\text{if }O\in B,\\
 j+1 &\text{if }O\notin B.
 \end{cases}
\]
Indeed, in the first case \(D'\) has degree \(j\), while in the second
the leading coefficient of \(J_j\) is \(j+k=2(k-1)\ne0\) by
Proposition~\ref{basic}.

Suppose \(v\le j\). Choose a monic polynomial \(f(X)\) of degree \(j\)
vanishing at every \(z\) with \((0,z)\in W'\).
For \(P_t\in W\setminus\{C_b\}\), we have \(N(P_t)\subseteq W'\),
so \(S(X,t)\mid f(X)V(X,t)\) by \eqref{detect} and the simplicity
of the roots of \(S(X,t)\).

Let \(c(Y)\) be the constant term of the quotient on dividing \(XfV\)
by \(S\) in \(X\). At each such \(t\) the quotient is divisible by \(X\),
so \(c(t)=0\). To determine the degree of \(c\), write
\[
                         XfV=\frac12 fS+fJ.
\]
Since \(\deg_X(fJ)<(q+1)/2+j\), only \(S_0,\ldots,S_{j-1}\) enter the
division of \(fJ\) by \(S\). Indeed, the quotient has \(X\)-degree at most
\(j-1\), so the remaining terms of \(S\) affect only the remainder.
Keeping just the first \(j\) terms of \(S\) gives a divisor of total degree \((q+1)/2\).

In \(fJ\) we may discard the terms of \(X\)-degree less than \((q+1)/2\).
What remains, apart from \(X^{(q+1)/2}J_j\), has total degree less than
\((q+1)/2+j\), so its quotient has total degree less than \(j\).
As \(X^{(q+1)/2}J_j\) contributes \(J_j/\lambda\) to \(c\) and
\(fS/2\) contributes only \(f(0)/2\), we obtain
\[
                         \deg(\lambda c-J_j)<j.
\]
Moreover, \(c\) is a polynomial in \(S_0,\ldots,S_{j-1}\) and
\(J_1,\ldots,J_j\), since \(S_0=\lambda\) is a nonzero constant.
Their derivatives vanish at \(t\) by Lemma~\ref{coefficients}, so
\(c'(t)=0\). Thus \(c\) has at least \(u-1\) double roots, contrary to
\(j\le\deg c\le j+1<2(u-1)\).

Now \(u\ge v>j\). If \(O\notin B\), then \(S_j'\) has degree \(j\)
and vanishes at the \(u\) parameters of \(W\), a contradiction.
Hence \(O\in B\) and \(k-1\ge u\ge v\ge k-1\).
This proves the assertion for \(a\), and we may now interchange
\(a\) and \(b\).
\end{proof}

The two sets in Lemma~\ref{twolines} force many lines to have the
same centre.

\begin{lemma}\label{joins}
Let \(a,b,O\) be as in Lemma~\ref{twolines} and put
\(n=|W(a,b)|=|W(b,a)|\).
If \(R\in B\setminus(a\cup b)\) and \(O\in a_R\), then at least
\(n\) lines through \(R\) meet \(B\) in at least four points and have
centre \(O\).
\end{lemma}
\begin{proof}
We show that the lines joining \(R\) to the points of one of the
two sets \(W(a,b),W(b,a)\) all have centre \(O\). None is a bisecant,
since every neighbour of a point of \(W(a,b)\) lies on \(b\), and
similarly for \(W(b,a)\).

Take \(a\) as \(Z=0\), \(b\) as \(X=0\) and \(R=(1:0:1)\).
Suppose that \(RP\) is a trisecant, where \(P\in W(a,b)\).
The midpoint of the two affine points lies on \(a_P=b\), so the
third point has first coordinate \(-1\). On \(RP\) the coordinate
\(x\mapsto 1/(x-1)\) sends \(R\) to infinity and \(P\) to zero.
The mean of \(0\) and \(-1/2\) is \(-1/4\), so \(C_R(RP)\) has
first coordinate \(-3\). Since \(a_R\) contains both \(O\) and
\(C_R(RP)\ne O\), it has equation \(X=-3Z\).

Thus, unless \(a_R\) has equation \(X=-3Z\) or \(X=0\), each of the
\(n\) lines joining \(R\) to \(W(a,b)\) meets \(B\) in at least four
points and has centre \(a_R\cap b=O\) by Lemma~\ref{concur}.
Interchanging \(X\) and \(Z\) gives the same conclusion for \(W(b,a)\)
unless \(a_R\) has equation \(Z=-3X\) or \(Z=0\).
The two lists of lines are disjoint, since \(9\ne1\) in odd characteristic.
\end{proof}

We can now recover a point with at least four neighbours from its
centroid line. This will allow us to count these lines without
multiplicity.

\begin{proposition}\label{inverse}
If \(P\in B\) has at least four neighbours, then \(C_{a_P}=P\).
In particular, distinct such points have distinct centroid lines.
\end{proposition}
\begin{proof}
Suppose otherwise and choose a counterexample \(P\) with as many
neighbours as possible. Put \(a=a_P\) and \(b=PC_a\). As observed
at the beginning of this section,
\[
                 N(P)\subseteq W(a,b),\qquad P\in W(b,a).
\]
Choose \(Q\in N(P)\setminus\{C_b\}\). Since \(P\ne C_a\), we can
apply Lemma~\ref{twolines} to \(Q,P\). Thus \(O=a\cap b\in B\) and
\(n=|W(a,b)|=|W(b,a)|\ge|N(P)|\).

By Proposition~\ref{basic}, \(O\) has a neighbour \(T\). Then
\(T\notin a\cup b\), \(T\in a_O\) and \(O\in a_T\).
By Lemma~\ref{joins}, at least \(n\) lines through \(T\) have centre
\(O\). Choose one of them, \(L\), different from \(a_O\). Since
\(|B\cap L|\ge4\) and \(L\) meets each of \(a,b\) in only one point,
it contains a further point \(R\) of \(B\) outside \(a\cup b\).

Now \(O=C_L\in a_R\), whereas \(R\notin a_O\), since \(L\cap a_O=T\).
Hence \(R\ne C_{a_R}\), as \(C_{a_R}\in a_O\) by Lemma~\ref{concur}.
Moreover, \(RO\) is not a bisecant, and \(RO\cap a_R=O\).
Thus Lemma~\ref{fixed}\textup{(i)} bounds the number of lines
through \(R\) with centre \(O\). By Lemma~\ref{joins} we obtain
\[
                      |N(R)|-1\ge n\ge |N(P)| ,
\]
contrary to the choice of \(P\).
\end{proof}

\section{Counting bisecants}\label{counting}

Let \(n_j\) be the number of \(j\)-secants of \(B\) and let \(K\) be the
largest \(j\) for which \(n_j>0\). We shall bound \(n_2\) and \(K\) by
counting neighbours, first on all of \(B\) and then off a \(K\)-secant.
The following identities will be used in both counts.

\begin{lemma}\label{counts}
We have
\begin{equation}\label{identities}
 n_2-3=\sum_{j\ge4}(j-3)n_j,\qquad
 \frac{3(q-1)(q-3)}4=\sum_{j\ge4}(j-2)(j-3)n_j .
\end{equation}
For each \(P\in B\),
\begin{equation}\label{pencil}
       \sum_{\substack{M\ni P\\|B\cap M|\ge4}}(|B\cap M|-3)
          =\frac{q-5}2+|N(P)|.
\end{equation}
\end{lemma}
\begin{proof}
By Proposition~\ref{basic} there are \(3(q^2-1)/4\) tangents, hence
\((q^2+4q+7)/4\) secants. Summing \(j-3\) over all secants gives
\[
           \frac{3(q+1)(q+3)}4-\frac{3(q^2+4q+7)}4=-3.
\]
Omitting the bisecants gives the first identity in \eqref{identities}.

Through \(P\) the corresponding sum is \(|B|-1-(q+3)=(q-5)/2\),
since each of the other points of \(B\) lies on just one of the
\((q+3)/2\) secants through \(P\). Omitting the bisecants gives
\eqref{pencil}. Summing \eqref{pencil} over \(P\in B\) counts each
\(j\)-secant with \(j\ge4\) exactly \(j\) times. Subtracting twice
the first identity in \eqref{identities} gives the second.
\end{proof}

In particular, \(K\ge4\) by \eqref{identities}.
To count neighbours off a line \(L\) with \(|B\cap L|\ge4\), we first
sum \eqref{pencil} over the points of \(B\) on \(L\). The only terms
missed in the first sum of \eqref{identities} come from lines meeting
\(L\) outside \(B\).

\begin{lemma}\label{outside}
Let \(L\) be a \(k\)-secant, \(k\ge4\), and let \(U_L\) be the sum of
\(|B\cap M|-3\) over all lines \(M\) with \(|B\cap M|\ge4\) meeting
\(L\) outside \(B\). Then
\[
             \sum_{P\in B\setminus L}|N(P)|=n_2+k\left(\frac{q+3}2-k\right)+U_L.
\]
\end{lemma}
\begin{proof}
In summing \eqref{pencil}, omit \(L\) at each point of \(B\cap L\).
Each other line in the sum occurs just once. Adding back the
contribution of \(L\) once, we obtain
\[
 n_2-3=(k-3)+\sum_{P\in B\cap L}\left(\frac{q+1}2-k+|N(P)|\right)+U_L
\]
by \eqref{identities}. The assertion follows since
\(\sum_{P\in B}|N(P)|=2n_2\).
\end{proof}

We record two observations which will also be used in
Section~\ref{small}. Let \(L\) be a \(k\)-secant, \(k\ge4\). If every point of
\(B\cap L\) has at least four neighbours, the \(k\) centroid lines
are distinct by Proposition~\ref{inverse} and concurrent by
Lemma~\ref{concur}. In this case all neighbours lie off \(L\), and
only the point of concurrence can be counted more than once. Thus
\begin{equation}\label{concurrent-count}
             4k\le\sum_{P\in B\cap L}|N(P)|\le |B|-k+(k-1)=\frac{3q+1}2.
\end{equation}

For the second observation fix \(P\in B\). In the notation of
Proposition~\ref{basic}, a \(j\)-secant \(X=z\) through \(P\), \(j\ge3\),
gives \(h'(-z)=0\), so \(f(-z)=u'(-z)\). Hence \eqref{key} gives
\[
                      (j-1)u'(-z)^2=-\kappa .
\]
Thus the values of \(j-1\) for all such secants lie in the same
square class.

For the rest of this section suppose that \(q\ge41\). We first
give an upper bound on \(K\).

\begin{lemma}\label{lengths}
We have \(K\le(q-11)/2\). Moreover, \(K\le11\) for \(q=41\) and \(K\le13\)
for \(q=43\).
\end{lemma}
\begin{proof}
Let \(L\) be a \(k\)-secant.
If \(q\ge47\) and \(k\ge(q-9)/2\), Lemma~\ref{fixed}\textup{(ii)} gives
\(2|N(P)|\ge3k-q-3\ge(q-33)/2\ge7\) for every \(P\in B\cap L\).
This contradicts \eqref{concurrent-count}, since \(4k\ge2(q-9)>(3q+1)/2\).
For \(q=41,43\) the same argument excludes \(k\ge(q-7)/2\).
The case \(q=45\) does not arise, as \(45\) is not a prime power.

It remains to exclude \(12\le k\le16\) for \(q=41\) and \(14\le k\le17\)
for \(q=43\). In each case \((k-1)/2\) is a nonsquare in \(\F\).
Hence no trisecant passes through any \(P\in B\cap L\).
Of the \((q+1)/2\) secants through \(P\) other than \(L\), the
\(|N(P)|\) bisecants each contain one point of \(B\setminus L\)
and the others at least three. Consequently
\[
                  \frac{3(q+1)}2-k\ge |N(P)|+3\left(\frac{q+1}2-|N(P)|\right).
\]
Thus \(|N(P)|\ge k/2\) for every \(P\in B\cap L\), contrary to
\eqref{concurrent-count} since \(k^2/2>(3q+1)/2\).
\end{proof}

We next bound the number of points of \(B\) on the centroid line
\(a_Q\) and, more precisely, the number of these points that can be
neighbours of \(Q\).

\begin{lemma}\label{neighbours}
Let \(Q\in B\) have at least four neighbours and put \(k=|B\cap a_Q|\).
Then \(k\le11\). Moreover, \(Q\) has at most eight neighbours, and
at most seven if \(k\le9\).
\end{lemma}
\begin{proof}
Put \(L=a_Q\). In counting neighbours of the points off \(L\), count
\(Q\) separately and allow three neighbours for each remaining point
\(P\). If \(|N(P)|\ge4\), the excess is at most \(|B\cap a_P|-3\).
By Proposition~\ref{inverse} these centroid lines are distinct and
different from \(L\). None passes through \(Q\), for otherwise
\(P=C_{a_P}\in a_Q=L\) by Lemma~\ref{concur}.

In the first sum in \eqref{identities} we may therefore omit both
\(L\) and all the terms corresponding to lines through \(Q\).
By \eqref{pencil},
\[
\begin{aligned}
 \sum_{P\in B\setminus L}|N(P)|
 &\le |N(Q)|+3(|B|-k-1)+n_2-3-(k-3)-\left(\frac{q-5}2+|N(Q)|\right)\\
 &=n_2+4(q+1)-4k.
\end{aligned}
\]
Comparing this with Lemma~\ref{outside} gives
\begin{equation}\label{local-count}
                         k\left(\frac{q+11}2-k\right)+U_L\le4(q+1).
\end{equation}
For \(11\le k\le(q-11)/2\) the quadratic in \(k\) on the left takes
its minimum at both endpoints. If \(q\ge47\), this minimum is
\(11(q-11)/2>4(q+1)\). For \(q=43\), \eqref{local-count} excludes
\(k=12,13\). Hence \(k\le11\) by Lemma~\ref{lengths}.

Of the \(k\) lines joining \(Q\) to \(B\cap L\), exactly \(|N(Q)|\)
are bisecants. Thus at most \(k-|N(Q)|\) lines in \eqref{pencil}
for \(Q\) meet \(L\) in \(B\). The others contribute to \(U_L\), so
\[
 U_L\ge \frac{q-5}2+|N(Q)|-(K-3)\bigl(k-|N(Q)|\bigr).
\]
Substituting in \eqref{local-count}, we obtain
\[
        (K-2)\bigl(k-|N(Q)|\bigr)\ge k\left(\frac{q+13}2-k\right)-\frac{7q+13}2.
\]
For \(k=8,9,10,11\) the right-hand side is \((q-37)/2\), \(q-29\),
\((3q-83)/2\), \(2q-56\), respectively. Using \(K\le(q-11)/2\) and
the sharper bounds of Lemma~\ref{lengths} for \(q=41,43\), we obtain
lower bounds of \(1,2,2,3\) for \(k-|N(Q)|\) in these four cases.
\end{proof}

As in the argument of Nagy and Weiner~\cite[Section~4.1]{NW}, we
combine the two identities in \eqref{identities}. The first bounds
the sum of the positive terms \(|N(P)|-3\) by \(n_2-3\). We shall use
the second to see how much is lost in this bound.

\begin{proposition}\label{limits}
We have
\[
              n_2<\frac{7q+13}2,\qquad K\left(\frac{q+9}2-K\right)<\frac{7q+13}2.
\]
\end{proposition}
\begin{proof}
Put
\[
 \delta=\sum_{k\ge4}(k-3)n_k-
   \sum_{\substack{P\in B\\|N(P)|\ge4}}\bigl(|N(P)|-3\bigr).
\]
By Proposition~\ref{inverse} the points in the second sum have
distinct centroid lines. Since \(N(P)\subseteq B\cap a_P\), each
such \(k\)-secant \(a_P\) contributes \(k-|N(P)|\) to \(\delta\).
Every other \(k\)-secant with \(k\ge4\) contributes \(k-3\).

Summing \(|N(P)|-3\) over \(B\) gives \(2n_2-3|B|\). Off a \(K\)-secant
\(L\) we obtain \(n_2+K((q+9)/2-K)-3|B|+U_L\) by Lemma~\ref{outside}.
Both sums are bounded by \(n_2-3-\delta\), the sum of the positive
terms. Thus
\begin{equation}\label{deficit}
              \max\left\{n_2,K\left(\frac{q+9}2-K\right)\right\}\le\frac{9q+3}2-\delta.
\end{equation}

To show that \(\delta>q-5\), omit two points of \(B\) on each
\(k\)-secant with \(k\ge4\) and count the ordered pairs of distinct
points of \(B\) remaining on that line. By \eqref{identities} there
are \(3(q-1)(q-3)/4\) such pairs in all.

On \(a_P\) with \(|N(P)|\ge4\), omit two neighbours of \(P\).
For \(k=|B\cap a_P|\) we have
\[
             (k-2)(k-3)\le5\bigl(|N(P)|-3\bigr)+16\bigl(k-|N(P)|\bigr).
\]
Indeed, if \(|N(P)|\le7\), at most five neighbours remain, giving
at most \(5(|N(P)|-3)\) ordered pairs. Each of the other \(k-|N(P)|\)
points occurs in at most \(2(k-3)\le16\) pairs by Lemma~\ref{neighbours}.
For \(|N(P)|=8\) the lemma gives \(k=10\) or \(11\), and the inequality
reduces to \(56\le57\) or \(72\le73\).

Every other \(k\)-secant with \(k\ge4\) gives at most \((K-2)(k-3)\)
pairs. Since \(16\le(q-9)/2\) and \(K\le(q-11)/2\) by Lemma~\ref{lengths},
summing and using \eqref{deficit} gives
\[
 \frac{3(q-1)(q-3)}4\le5(n_2-3-\delta)+\frac{q-9}2\delta
             \le\frac{15(3q-1)}2+\frac{q-29}2\delta .
\]
Rearranging, we obtain
\[
           2(q-29)(\delta-q+5)\ge(q-41)(q+7)+36>0.
\]
Thus \(\delta>q-5\), and the assertion follows from \eqref{deficit}.
\end{proof}

\begin{proof}[Proof of Theorem~\ref{main} for \(q\ge41\)]
By \eqref{identities} and Proposition~\ref{limits},
\[
 \frac{3(q-1)(q-3)}4\le(K-2)(n_2-3)<\frac{7(q+1)}2(K-2).
\]
Since \(3(q-1)(q-3)>98(q+1)\) for \(q\ge41\), we have \(K\ge10\).
On the other hand, \(K\le(q-11)/2\) by Lemma~\ref{lengths}.
Taking the minimum at the endpoints of this interval gives
\[
 K\left(\frac{q+9}2-K\right)\ge5(q-11)\ge\frac{7q+13}2,
\]
contrary to Proposition~\ref{limits}. Thus \(B\) is of Rédei type
and the assertion follows from Result~\ref{cs}.
\end{proof}

\section{The orders 27 and 25}\label{small}

It remains to exclude \(K\le(q+1)/2\) for \(q=27\) and \(q=25\). In the
first case the square class observation preceding Lemma~\ref{lengths}
determines the number of neighbours of each point modulo three.

\begin{proof}[Proof of Theorem~\ref{main} for \(q=27\)]
Fix \(P\in B\). By Proposition~\ref{basic}, each of the \(15\)
secants \(L\) through \(P\) contributes \(1\) or \(-1\) modulo three
to the sum
\[
                 \sum_{L\ni P}(|B\cap L|-1)=|B|-1=41 .
\]
At least one contributes \(-1\), since \(15\not\equiv41\pmod3\).
As \(-1\) is a nonsquare in \(\mathbb F_{27}\), all secants through
\(P\) other than bisecants contribute \(-1\) modulo three. Hence
\(3\mid k\) for every \(k\)-secant with \(k\ge3\), and
\[
              |N(P)|-(15-|N(P)|)\equiv41\pmod3,\qquad
              |N(P)|\equiv1\pmod3 .
\]
If \(P\) has more than one neighbour, it has at least four. As
\(N(P)\subseteq B\cap a_P\) and \(3\mid |B\cap a_P|\), we have
\(|N(P)|\le |B\cap a_P|-2\). These centroid lines are distinct by
Proposition~\ref{inverse}. Hence by \eqref{identities},
\[
 2n_2-42=\sum_{P\in B}(|N(P)|-1)
 \le\sum_{k\ge4}(k-3)n_k=n_2-3 .
\]
Thus \(n_2\le39\). But \(K\le14\) and the second identity in
\eqref{identities} give \(468\le12(n_2-3)\), so \(n_2\ge42\),
a contradiction.
\end{proof}

We now take \(q=25\), so \(|B|=39\) and \(K\le13\). By
Proposition~\ref{basic} there are no \(6\)- or \(11\)-secants.
On a \(k\)-secant with \(k\ge12\), Lemma~\ref{fixed}\textup{(ii)}
would give \(2|N(P)|\ge3k-28\ge8\) at each point \(P\) of \(B\)
on the line, contrary to \eqref{concurrent-count}. Hence \(K\le10\).

We now count the neighbours of points of \(B\) on \(k\)-secants with
\(k\ge7\). This will rule out \(k=7,9,10\). For \(P\in B\), let
\(i(P)\) be the number of \(8\)-secants through \(P\).

\begin{lemma}\label{table25}
Let \(P\in B\). If \(P\) lies on a \(7\)- or a \(9\)-secant, it has
six neighbours. If it lies on a \(10\)-secant, it has four.
If \(i(P)=1\) or \(2\), then \(|N(P)|\) must be one of the values
in the corresponding row of the table.
\[
\begin{array}{c|c}
 i(P) & \text{Possible values of } |N(P)|\\ \hline
 1 & 1,4\\
 2 & 2,6,8
\end{array}
\]
\end{lemma}
\begin{proof}
Let \(k\) be the largest size of a secant through \(P\).
We may assume that \(7\le k\le10\).
Take a \(k\)-secant through \(P\) at infinity, with \(P=P_0\) and
\(O\in B\), as in the proof of Lemma~\ref{fixed}\textup{(i)}.
The other thirteen secants through \(P\) are the lines \(Y=z\) for
which \(s(z)=0\), and have sizes \(w(z)+1\). Put \(g(X)=F(X,0)/c\).
Then \(\deg g=r=14-k\) and
\[
             H(X,0)/c=s(X)+(X^{25}-X)g(X).
\]
By the product rule,
\[
 g(X)\sum_{s(y)=0}w(y)\frac{s(X)}{X-y}-g'(X)s(X)
 =\frac{g s'-g's-g^2}{H(X,0)/(cs(X))}.
\]
The left-hand side is a polynomial. Since \(2r<12+r\) and
\(13-r=k-1\ne0\) in \(\F\) by Proposition~\ref{basic}, the numerator
and denominator on the right have degree \(12+r\) and leading
coefficients \((k-1)/c\) and \(1/c\), respectively. Thus the
polynomial is constant, equal to \(k-1\). Evaluating at a root \(z\)
of \(s\) and using \(H_X(z,0)/c=s'(z)-g(z)\), we obtain
\begin{equation}\label{pencil25}
 w(z)g(z)s'(z)=k-1,\qquad
 g(z)=s'(z)\quad\text{if }w(z)\ge2.
\end{equation}

Since \(5\nmid13\), we may translate the thirteen roots of \(s\) to
have sum zero and then identify sets differing by a nonzero scalar.
These affine changes of the second coordinate preserve the section sizes.
This leaves \(8\,714\) sets.

For each of these sets and each \(7\le k\le10\), we interpolate \(g\)
at \(15-k\) of the roots. By \eqref{pencil25} it suffices to try
\(s'(z)\) and \((k-1)/s'(z)\) at each of them.
We discard the interpolants of degree less than \(14-k\) and those
failing this test at a remaining root.

Finally, by repeated division by \(X-z\), we check that
\(s+(X^{25}-X)g\) splits over the thirteen roots with multiplicities
\(w(z)\) prime to five and satisfying \eqref{pencil25}. Since \(k\)
is maximal at \(P\), we require \(1\le w(z)\le k-1\).

The computer search gives ten distinct multisets of secant sizes,
each consisting of \(k\) and the thirteen values \(w(z)+1\).
The size \(7\) occurs only when \(k=9\). Counting the occurrences
of \(2\) and \(8\) in each multiset gives the assertion.
\end{proof}

\begin{proof}[Proof of Theorem~\ref{main} for \(q=25\)]
By Lemma~\ref{table25}, on a \(7\)-, \(9\)- or \(10\)-secant \(L\)
the sum \(\sum_{P\in B\cap L}|N(P)|\) would be \(42\), \(54\) or \(40\),
respectively, whereas \eqref{concurrent-count} bounds it by \(38\).
Thus \(K\le8\) and the only possible values of \(k\ge4\) are \(4,5,8\).
Hence \eqref{identities} gives
\[
 n_4+3n_5+15n_8=198,\qquad n_2=201-n_5-10n_8\ge135-5n_8 .
\]

Any two \(8\)-secants meet in \(B\), since for \(R\notin B\) we have
\(\sum_{L\ni R}(|B\cap L|-1)=39-26=13\).
Since \(N(P)\subseteq B\cap a_P\) for \(P\in B\), \eqref{pencil} gives
\(5i(P)\le10+|N(P)|\le10+K\le18\), so \(i(P)\le3\).
Counting incidences and pairs gives
\[
 \sum_{P\in B}i(P)=8n_8,\qquad
 \sum_{P\in B}\binom{i(P)}2=\binom{n_8}2 .
\]
Since \(2i-\binom i2\le3\) for every integer \(i\), we have
\(16n_8-\binom{n_8}2\le117\). Since \(15n_8\le198\), we have \(n_8\le13\), so this improves to \(n_8\le10\).

We allow \(5-i(P)\) neighbours at \(P\). Suppose first that
\(|N(P)|\le5\). For \(i(P)=1,2\), Lemma~\ref{table25} gives at most
four and two neighbours, respectively. Thus the allowance suffices
unless \(i(P)=3\), when we allow three more.

If \(|N(P)|\ge6\), then \(a_P\) is an \(8\)-secant. Since \(P\notin a_P\),
the \(i(P)\) lines meet \(a_P\) in distinct points of \(B\).
None is a neighbour of \(P\), as its join to \(P\) is an \(8\)-secant.
Hence \(|N(P)|\le8-i(P)\), so again three more suffice.
By Proposition~\ref{inverse} there are at most \(n_8\) such points \(P\).

Let \(z\) be the number of points on three \(8\)-secants. Summing
over \(B\) gives
\[
                 270-10n_8\le2n_2\le5\cdot39-8n_8+3z+3n_8 .
\]
Each of the \(z\) points accounts for three pairs of \(8\)-secants.
Hence
\[
                  75\le5n_8+3z\le5n_8+\binom{n_8}2 .
\]
It follows that \(n_8=9\) or \(10\). By inclusion-exclusion the
\(8\)-secants cover \(8n_8-\binom{n_8}2+z\) points of \(B\), so
\(z\le4\) in either case. This contradicts \(75\le5n_8+3z\).

Thus \(B\) is of Rédei type, and Result~\ref{cs} completes the proof.
\end{proof}

\section*{Use of artificial intelligence}

The authors arrived at the proof of the main theorem through
interactive discussions with ChatGPT. The original manuscript was
considerably longer. In preparing the present version, the authors
took particular care to simplify the arguments and make the proofs
easier for human readers to follow.
ChatGPT was also used to check the proofs, carry out the computations
for \(q=25\) and prepare the manuscript. The authors assume full
responsibility for the content of the paper.

\section*{Acknowledgements}

Both authors acknowledge support from project~153080 (ADVANCED\_25).
Bence Csajbók received additional support from projects~151504
(EXCELLENCE\_24) and~152582 (SNN\_25). The Ministry of Culture and
Innovation of Hungary funded these projects through the National
Research, Development and Innovation Fund. Bence Csajbók also
acknowledges the János Bolyai Research Scholarship of the Hungarian
Academy of Sciences.


\begin{thebibliography}{9}
\small\setlength{\itemsep}{2pt}\setlength{\parsep}{0pt}\setlength{\parskip}{0pt}
\bibitem{BB} S. Ball and A. Blokhuis,
\href{https://cpb-us-w2.wpmucdn.com/sites.udel.edu/dist/d/5653/files/2017/02/RamanujanChapterHFiniteFields-wog9la.pdf\#page=29}{Lacunary polynomials over finite fields}.
In G. L. Mullen and D. Panario (eds.), \emph{Handbook of Finite Fields},
CRC Press, 2013, \S14.2.
\bibitem{B} A. Blokhuis,
\href{https://doi.org/10.1007/BF01305953}{On the size of a blocking set in \(\PG(2,p)\)}.
\emph{Combinatorica} \textbf{14} (1994), 111--114.
\bibitem{BBW} A. Blokhuis, A. E. Brouwer and H. A. Wilbrink,
\href{https://d-nb.info/1207625930/34}{Blocking sets in \(\PG(2,p)\) for small \(p\), and partial spreads in \(\PG(3,7)\)}.
\emph{Adv. Geom.} \textbf{3} (2003), suppl., S245--S253.
\bibitem{BPS} A. Blokhuis, R. Pellikaan and T. Szőnyi,
\href{https://doi.org/10.1006/jcta.1996.2736}{Blocking sets of almost Rédei type}.
\emph{J. Combin. Theory Ser. A} \textbf{78} (1997), 141--150.
\bibitem{Cs} B. Csajbók,
\href{https://arxiv.org/abs/2610.31516}{Functions determining \((q+3)/2\) directions over the finite field with \(q\) elements}.
\mbox{arXiv:2610.31516} (2026).
\bibitem{NW} Z. L. Nagy and Zs. Weiner,
\href{https://arxiv.org/abs/2605.23644v2}{Balanced intersection size distributions in finite geometries and vector spaces}.
\mbox{arXiv:2605.23644v2} (2026).
\bibitem{PS} F. Pambianco and L. Storme,
\href{https://biblio.ugent.be/publication/682328}{Minimal blocking sets in \(\PG(2,9)\)}.
\emph{Ars Combin.} \textbf{89} (2008), 223--234.
\end{thebibliography}
\end{document}